\documentclass[11pt,a4paper]{article}

\usepackage{amsmath,amssymb,amsthm}
\usepackage[margin=25mm]{geometry}
\usepackage{needspace,url}
\usepackage{enumitem}

\newtheorem{theorem}{Theorem}[section]
\newtheorem{lemma}[theorem]{Lemma}
\newtheorem{proposition}[theorem]{Proposition}
\newtheorem{corollary}[theorem]{Corollary}

\DeclareMathOperator{\re}{Re}

\newcommand{\doi}[2]{#2}
\newcommand{\href}[2]{#2}
\newcommand{\Email}[1]{\url{#1}}

\title{\vspace{-1.6cm}\LARGE\bfseries
  Hurwitz stability of Hankel determinants\\[3pt]
  of Laguerre polynomials}

\newcommand{\AuthorNote}{%
  Corresponding author.\newline
  \textit{E-mail addresses}\quad
  \Email{shi-wenle@hotmail.com} (W. Shi),
  \Email{xiaoqqcs@hotmail.com} (Q. Xiao).%
}

\author{%
  Wenle Shi\quad and\quad
  Qiqi Xiao\thanks{\protect\AuthorNote}\\[6pt]
  {\small\itshape School of Mathematical Sciences,
    Dalian University of Technology,}\\[-2pt]
  {\small\itshape Dalian 116024, P. R. China}%
}

\date{\vspace{-1.5em}}

\begin{document}

\maketitle
\begin{abstract}
	Let $L_k(z)$ denote the $k$th Laguerre polynomial.
	Fisk conjectured that, for all integers $n\geq1$ and $r\geq0$,
	the Hankel determinant
	$H_{n,r}(z)=\det[L_{r+i+j}(-z)]_{i,j=0}^{n-1}$
	is weakly Hurwitz stable and that all its nonzero coefficients
	have sign $(-1)^{\binom{n}{2}}$.
	In this paper, we prove Fisk's conjecture.
\end{abstract}

\section{Introduction}

Let $g=(g_k(z))_{k\geq0}$ be a sequence of real polynomials.
For integers $n\geq1$ and $r\geq0$, the \emph{Hankel determinant}
of order $n$ and shift $r$ associated with $g$ is defined by
\begin{align*}
	H_{n,r}(g;z)=\det[g_{r+i+j}(z)]_{i,j=0}^{n-1}.
\end{align*}

It is well known that the $k$th Laguerre polynomial is given by
\begin{align*}
	L_k(x)=\sum_{\ell=0}^k\binom{k}{\ell}\frac{(-x)^\ell}{\ell!}.
\end{align*}
Throughout this paper, we write
\begin{align*}
	p_k(z)=L_k(-z)
	=\sum_{\ell=0}^k\binom{k}{\ell}\frac{z^\ell}{\ell!}
\end{align*}
and
\begin{align}\label{eq:H}
	H_{n,r}(z)=H_{n,r}(p;z)
	=\det[p_{r+i+j}(z)]_{i,j=0}^{n-1}.
\end{align}
When $n=2$, the negative of the Hankel determinant
in \eqref{eq:H} is the \emph{Tur\'an expression} associated
with the sequence $(p_k(z))_{k\geq0}$, namely,
$-H_{2,r}(z)=p_{r+1}(z)^2-p_r(z)p_{r+2}(z)$.
A nonzero polynomial is called \emph{weakly Hurwitz stable}
if all its zeros lie in the closed left half-plane $\re z\leq0$
and \emph{strictly Hurwitz stable} if all its zeros lie in the
open left half-plane $\re z<0$.

The Hurwitz stability of Tur\'an expressions has been
studied for various families of polynomials.
Ding and Zhu~\cite[Theorem~2.2]{DZ} gave criteria for Hurwitz
stability of Tur\'an expressions arising from differential recurrences.
Zhu~\cite[Theorem~3.2]{ZSW} studied weak Hurwitz stability of Tur\'an
expressions for Stirling--Whitney--Riordan row polynomials.
Liu and Yan~\cite{LY} studied the weak Hurwitz stability
of reverse strong Tur\'an expressions.
Chasse, Grabarek and Visontai~\cite{CGV} studied the zero-free
regions of Tur\'an expressions associated with classical
orthogonal polynomials.
Using a first-order recurrence, Guo~\cite[Theorem~3.1]{Guo}
established weak Hurwitz stability of nonzero Hankel
determinants of order three for a class of polynomial sequences.
Shi~\cite{Shi} proved the weak Hurwitz stability of extended
Tur\'an expressions associated with the reflected Laguerre
polynomials.

For $n\geq1$, $r\geq0$ and $z\neq0$, define
\begin{align}\label{eq:Bdef}
	B_{n,r}(z)=\frac{H_{n,r}(z)}{z^{n(n-1)}}.
\end{align}
We are now ready to state our main result.

\begin{theorem}\label{thm:main}
For integers $n\geq1$ and $r\geq0$, the quotient in
\eqref{eq:Bdef} extends to a polynomial $B_{n,r}$
of degree $nr$ satisfying
$(-1)^{\binom{n}{2}}B_{n,r}(0)>0$. Moreover,
\begin{align}\label{eq:product}
  B_{n,r}(z)B_{n,r}(w)=
  \sum_{\substack{a,b\ge0\\a+b\le nr}}c_{a,b}(z+w)^a(zw)^b,
  \qquad c_{a,b}>0.
\end{align}
\end{theorem}

As an application, we prove the following conjecture of Fisk.

\begin{corollary}[{Fisk's conjecture \cite[pp.~652--653]{Fisk}}]\label{cor:fisk}
For every $n\ge1$ and $r\ge0$, the polynomial
\begin{align*}
  H_{n,r}(z)=\det[L_{r+i+j}(-z)]_{i,j=0}^{n-1}
\end{align*}
is weakly Hurwitz stable. Moreover, the polynomial
$(-1)^{\binom{n}{2}}H_{n,r}(z)$
has nonnegative coefficients.
\end{corollary}

The paper is organized as follows.
In Section~\ref{sec:factor}, we determine the exact power of $z$
dividing $H_{n,r}(z)$ and derive a coefficient formula for
$H_{n,r}(z)H_{n,r}(w)$.
In Section~\ref{sec:pair}, we obtain a two-term expansion
for  $B_{n,r}(z)B_{n,r}(w)$.
In Section~\ref{sec:positive}, we prove
Theorem~\ref{thm:main} and Corollary~\ref{cor:fisk}.

\section{Finite differences and Vandermonde determinants}\label{sec:factor}

Fix $n\geq1$ and $r\geq0$. We first determine the degree of $H_{n,r}(z)$ and its order
of vanishing at the origin. We then derive a coefficient
formula for $H_{n,r}(z)H_{n,r}(w)$.
Let $\Delta$ denote the forward difference operator defined by
$\Delta p_k(z)=p_{k+1}(z)-p_k(z)$, and set
$f_h(z)=\Delta^h p_r(z)$ for $h\geq0$.
We adopt the convention that $\binom{k}{j}=0$
if $j<0$ or $j>k$.

\begin{lemma}\label{lem:diff}
  For all integers $r,h\geq 0$, we have
\begin{align}\label{eq:diff}
  f_h(z)=\sum_{\ell=0}^r\binom r\ell
  \frac{z^{h+\ell}}{(h+\ell)!}.
\end{align}
\end{lemma}

\begin{proof}
  Recall that
$p_r(z)=\sum_{k=0}^r\binom rk\frac{z^k}{k!}$.
  By Pascal's identity, we have
$\Delta\binom rk
  =\binom{r+1}{k}-\binom rk
  =\binom r{k-1}$.
  Iterating this identity $h$ times yields
$\Delta^h\binom rk=\binom r{k-h}$,
  where $\binom rj=0$ if $j<0$ or $j>r$.
  Consequently,
\begin{align*}
  f_h(z)
  =\Delta^h p_r(z)
  =\sum_{k=h}^{r+h}\binom r{k-h}\frac{z^k}{k!}
  =\sum_{\ell=0}^r\binom r\ell
  \frac{z^{h+\ell}}{(h+\ell)!},
\end{align*}
  where the last equality follows by setting $\ell=k-h$.
\end{proof}

We now express $H_{n,r}(z)$ in terms of forward differences.

\begin{lemma}[{\cite[Theorem~6.1]{SpiveySteil}}]
  \label{lem:binomial}
  Let $\{a_j\}_{j\geq0}$ be a sequence of real numbers
  and let $t\in\mathbb R$. Define
\begin{align*}
  b_h=\sum_{j=0}^h\binom hj t^{h-j}a_j,
  \qquad h\geq0.
\end{align*}
  Then, for every $n\geq1$,
$\det[b_{i+j}]_{i,j=0}^{n-1}
  =\det[a_{i+j}]_{i,j=0}^{n-1}$.
\end{lemma}

For each real $z$, take $a_j=p_{r+j}(z)$ and $t=-1$ in
Lemma~\ref{lem:binomial}. The binomial expansion of the $h$th
forward difference gives
\begin{align*}
  b_h
  =\sum_{j=0}^h(-1)^{h-j}\binom hj p_{r+j}(z)
  =\Delta^h p_r(z)
  =f_h(z).
\end{align*}
Since $a_{i+j}=p_{r+i+j}(z)$ and
$b_{i+j}=f_{i+j}(z)$, it follows from
Lemma~\ref{lem:binomial} that
\begin{align}\label{eq:hankel-diff}
	H_{n,r}(z)
	=\det[p_{r+i+j}(z)]_{i,j=0}^{n-1}
	=\det[f_{i+j}(z)]_{i,j=0}^{n-1}.
\end{align}
Since both sides of \eqref{eq:hankel-diff} are polynomials in $z$,
the identity holds for complex $z$ as well.
By Lemma~\ref{lem:diff}, we have $f_{h+1}'(z)=f_h(z)$
for $h\geq0$, $f_0(0)=1$, and $f_h(0)=0$ for $h\geq1$.

For $X=(X_1,\ldots,X_q)$, we denote the
Vandermonde determinant by
\begin{align*}
	V(X)
	=V(X_1,\ldots,X_q)
	=\det[X_j^{i-1}]_{i,j=1}^{q}
	=\prod_{1\leq i<j\leq q}(X_j-X_i).
\end{align*}
We adopt the convention that empty sums are zero,
while empty products and determinants of order zero
are one.  
We recall the following generalization of
the Vandermonde determinant formula.

\begin{lemma}[{\cite[Proposition~1]{Kdet}}]
	\label{lem:vander}
	Let $g_i(x)$ be a polynomial of degree $i$
	with leading coefficient $a_i$ for $0\leq i<q$.
	Then
	$\det[g_{i-1}(X_j)]_{i,j=1}^{q}
		=V(X)\prod_{i=0}^{q-1}a_i$.
\end{lemma}

For a monomial $M$ and a polynomial $F$, we denote
by $[M]F$ the coefficient of $M$ in $F$.
When extracting coefficients with respect to certain
variables, we regard the remaining variables as
parameters. 

\begin{lemma}\label{lem:factor}
The quotient in \eqref{eq:Bdef} is a polynomial of degree $nr$ with
\begin{align*}
  B_{n,r}(0)=(-1)^{\binom n2}\prod_{j=0}^{n-1}\frac{j!}{(n-1+j)!}.
\end{align*}
\end{lemma}

\begin{proof}
  We first show that $B_{n,r}(z)$ is a polynomial of degree
  at most $nr$. By \eqref{eq:diff}, we have
\begin{align*}
  f_{i+j}(z)
  =z^{i+j}\sum_{\ell=0}^r\binom r\ell
  \frac{z^\ell}{(i+j+\ell)!}.
\end{align*}
  Factoring $z^i$ from row $i$ and $z^j$ from column $j$
  of the determinant in \eqref{eq:hankel-diff}, we obtain
\begin{align*}
  H_{n,r}(z)
  =z^{n(n-1)}
  \det\left[
  \sum_{\ell=0}^r\binom r\ell
  \frac{z^\ell}{(i+j+\ell)!}
  \right]_{i,j=0}^{n-1},
\end{align*}
  where we have used $2\sum_{i=0}^{n-1}i=n(n-1)$.
  It follows from \eqref{eq:Bdef} that
\begin{align}\label{eq:B}
  B_{n,r}(z)=
  \det\left[
  \sum_{\ell=0}^r\binom r\ell
  \frac{z^\ell}{(i+j+\ell)!}
  \right]_{i,j=0}^{n-1}.
\end{align}
  Since each entry is a polynomial of degree $r$, we have
  $\deg B_{n,r}(z)\leq nr$.

  We next determine the constant term and the coefficient
  of $z^{nr}$. By \eqref{eq:B}, each product in the expansion contains
  $n$ entries of degree $r$. To obtain degree $nr$, we must take
  the term of degree $r$ in every entry. For the constant term,
  we must take the constant term in every entry. Thus
$B_{n,r}(0)
  =\det\left[\frac{1}{(i+j)!}\right]_{i,j=0}^{n-1}$
  and
  $[z^{nr}]B_{n,r}(z)
  =\det\left[\frac{1}{(r+i+j)!}\right]_{i,j=0}^{n-1}$.

  To evaluate both determinants, we claim that for every
  integer $m\geq0$,
\begin{align}\label{eq:factorial}
  \det\left[\frac{1}{(m+i+j)!}\right]_{i,j=0}^{n-1}
  =(-1)^{\binom n2}
  \prod_{j=0}^{n-1}\frac{j!}{(m+n-1+j)!}.
\end{align}
  Indeed, reversing the order of the columns introduces
  a factor of $(-1)^{\binom n2}$. Multiplying row $i$
  of the resulting determinant by $(m+i+n-1)!$,
  we obtain the $(i,j)$-entry
$\frac{(m+i+n-1)!}{(m+i+n-1-j)!}
  =\prod_{k=1}^{j}(m+i+n-k)$,
  which is a monic polynomial of degree $j$ in $i$.
  Applying Lemma~\ref{lem:vander} to the transpose of
  the resulting matrix gives
\begin{align*}
  V(0,1,\ldots,n-1)
  =\prod_{0\leq i<j\leq n-1}(j-i)
  =\prod_{j=0}^{n-1}j!.
\end{align*}
  Dividing by the row factors and accounting for the
  column reversal proves \eqref{eq:factorial}.

  Finally, setting $m=0$ in \eqref{eq:factorial} gives
  the desired value of $B_{n,r}(0)$, while setting $m=r$
  yields
\begin{align*}
  [z^{nr}]B_{n,r}(z)
  =(-1)^{\binom n2}
  \prod_{j=0}^{n-1}\frac{j!}{(r+n-1+j)!}
  \neq0.
\end{align*}
  Hence $\deg B_{n,r}(z)=nr$, completing the proof.
\end{proof}

When $r=0$, Lemma~\ref{lem:factor} shows that $B_{n,0}$ is a
nonzero constant. Thus \eqref{eq:product} holds with
$c_{0,0}=B_{n,0}(0)^2$. 

Our next goal is to express $H_{n,r}(z)H_{n,r}(w)$ as a coefficient
of a polynomial involving a single Vandermonde determinant.
We first treat one Hankel determinant.

The largest index of $f_h$ in \eqref{eq:hankel-diff} is $2n-2$.
Set $N=2n-2$ and arrange these polynomials in reverse order as
the coefficients of
\begin{align*}
  F_u(t)=\sum_{h=0}^{N}f_h(u)t^{N-h}.
\end{align*}
This order lets us recover every entry of the Hankel matrix by
extracting the same power of $t$. Indeed, only the term of degree
$N-h$ in $F_u(t)$ contributes to the coefficient of $t^N$ in
$t^hF_u(t)$, so
\begin{align}\label{eq:rule}
  [t^N]\bigl(t^h F_u(t)\bigr)=f_h(u),
  \qquad 0\leq h\leq N.
\end{align}

The following lemma is a coefficient extraction
form of Heine's formula for Hankel determinants.
It follows from the result of Luque and Thibon
\cite[Eq.~(7)]{LT} by taking $k=1$ and using
\eqref{eq:rule}.
For completeness, we give a direct proof.

\begin{lemma}\label{lem:square}
	Let $N=2n-2$. For $\boldsymbol{x}=(x_1,\ldots,x_n)$, we have
	\begin{align*}
		[x_1^N\cdots x_n^N]
		\left(V(\boldsymbol{x})^2
		\prod_{j=1}^n F_u(x_j)\right)
		=n!\,H_{n,r}(u).
	\end{align*}
\end{lemma}

\begin{proof}
	We first express $H_{n,r}(u)$ in terms of a
	Vandermonde determinant by coefficient extraction.
	By \eqref{eq:hankel-diff}, we have
	$H_{n,r}(u)=\det[f_{i+j-2}(u)]_{i,j=1}^{n}$.
	For each column $j$, introduce a variable $x_j$.
	By \eqref{eq:rule}, we have
	\begin{align*}
		f_{i+j-2}(u)
		=[x_j^N]\bigl(x_j^{i+j-2}F_u(x_j)\bigr).
	\end{align*}
	Since each term in the determinant expansion contains
	exactly one entry from each column and $x_j$ occurs
	only in column $j$, we may extract the coefficients
	after taking the determinant. Thus
	\begin{align*}
		H_{n,r}(u)
		&=[x_1^N\cdots x_n^N]
		\det[x_j^{i+j-2}F_u(x_j)]_{i,j=1}^{n}.
	\end{align*}
	Factoring $x_j^{j-1}F_u(x_j)$ out of column $j$ and
	using the Vandermonde determinant formula, we obtain
	\begin{align}\label{eq:one-vander}
		H_{n,r}(u)
		&=[x_1^N\cdots x_n^N]
		\left(
		\det[x_j^{i-1}]_{i,j=1}^{n}
		\prod_{j=1}^{n}x_j^{j-1}
		\prod_{j=1}^{n}F_u(x_j)
		\right)\notag\\
		&=[x_1^N\cdots x_n^N]
		\left(
		V(\boldsymbol{x})
		\prod_{j=1}^{n}x_j^{j-1}
		\prod_{j=1}^{n}F_u(x_j)
		\right).
	\end{align}
	
	To obtain the square of the Vandermonde determinant,
	we now symmetrize the expression in
	\eqref{eq:one-vander} over all permutations
	of the variables.
	Let $\mathfrak S_n$ denote the symmetric group on
	$\{1,\ldots,n\}$. Recall that
	\begin{align}\label{eq:vander-expansion}
		V(\boldsymbol{x})
		=\sum_{\sigma\in\mathfrak S_n}
		\operatorname{sgn}(\sigma)
		\prod_{j=1}^{n}x_{\sigma(j)}^{j-1}.
	\end{align}
	Both the monomial $x_1^N\cdots x_n^N$ and
	the product $\prod_{j=1}^{n}F_u(x_j)$ are invariant
	under any permutation of the variables, whereas
	$V(x_{\sigma(1)},\ldots,x_{\sigma(n)})
		=\operatorname{sgn}(\sigma)V(\boldsymbol{x})$.
	Hence, replacing $x_j$ by $x_{\sigma(j)}$ in
	\eqref{eq:one-vander} gives
	\begin{align*}
		H_{n,r}(u)
		&=[x_1^N\cdots x_n^N]
		\left(
		V(\boldsymbol{x})
		\operatorname{sgn}(\sigma)
		\prod_{j=1}^{n}x_{\sigma(j)}^{j-1}
		\prod_{j=1}^{n}F_u(x_j)
		\right).
	\end{align*}
	Summing over all $\sigma\in\mathfrak S_n$ and using
	the linearity of coefficient extraction, we obtain
	\begin{align*}
		n!H_{n,r}(u)
		&=[x_1^N\cdots x_n^N]
		\Biggl(
		V(\boldsymbol{x})
		\prod_{j=1}^{n}F_u(x_j)
		\sum_{\sigma\in\mathfrak S_n}
		\operatorname{sgn}(\sigma)
		\prod_{j=1}^{n}x_{\sigma(j)}^{j-1}
		\Biggr)\\
		&=[x_1^N\cdots x_n^N]
		\left(
		V(\boldsymbol{x})^2
		\prod_{j=1}^{n}F_u(x_j)
		\right),
	\end{align*}
	where the last equality follows from
	\eqref{eq:vander-expansion}.
	This completes the proof.
\end{proof}

To combine the two squared Vandermonde determinants
arising from Lemma~\ref{lem:square}, we recall
Cauchy's determinant formula.

\begin{lemma}[{\cite[Eq.~(2.7)]{Kdet}}]\label{lem:cauchy}
	Let $X=(X_1,\ldots,X_q)$ and $Y=(Y_1,\ldots,Y_q)$.
	If $X_i+Y_j\neq0$ for all $1\leq i,j\leq q$, then
	\begin{align*}
		\det\left[\frac{1}{X_i+Y_j}\right]_{i,j=1}^q
		= V(X)V(Y)\prod_{i,j=1}^{q}(X_i+Y_j)^{-1}.
	\end{align*}
\end{lemma}

Let $a_1,\ldots,a_n,b_1,\ldots,b_n$ be indeterminates,
and write $\boldsymbol{a}=(a_1,\ldots,a_n)$ and
$\boldsymbol{b}=(b_1,\ldots,b_n)$.
We arrange the columns of the Vandermonde determinant
in the order $a_1,b_1,\ldots,a_n,b_n$ and define
\begin{align*}
	R(\boldsymbol{a},\boldsymbol{b})
	=V(a_1,b_1,\ldots,a_n,b_n)
	\left( \displaystyle\prod_{k=1}^n(b_k-a_k)\right) ^{-1}.
\end{align*}
Since the denominator divides the Vandermonde product,
$R(\boldsymbol{a},\boldsymbol{b})$ is a polynomial.
In each variable, the numerator and denominator have
degrees $2n-1$ and $1$, respectively.
Hence $R(\boldsymbol{a},\boldsymbol{b})$ has degree
$2n-2=N$ in each variable.

\begin{lemma}\label{lem:join}
	For every $n\geq1$, we have
	\begin{align}\label{eq:join}
		n!\,H_{n,r}(z)H_{n,r}(w)
		=[a_1^Nb_1^N\cdots a_n^Nb_n^N]
		\left(
		R(\boldsymbol{a},\boldsymbol{b})
		\prod_{k=1}^n F_z(a_k)F_w(b_k)
		\right).
	\end{align}
\end{lemma}

\begin{proof}
	Applying Lemma~\ref{lem:square} twice gives the factor
	$V(\boldsymbol{a})^2V(\boldsymbol{b})^2$.
	We express it in terms of
	$R(\boldsymbol{a},\boldsymbol{b})$. 
	For $\sigma\in\mathfrak S_n$, write
	$\boldsymbol{b}_{\sigma}
	=(b_{\sigma(1)},\ldots,b_{\sigma(n)})$.
	Since permuting the $b$-columns of the Vandermonde
	determinant contributes a factor of
	$\operatorname{sgn}(\sigma)$, we have
	\begin{align*}
		R(\boldsymbol{a},\boldsymbol{b}_{\sigma})
		=V(a_1,b_1,\ldots,a_n,b_n)
		\operatorname{sgn}(\sigma)
		\prod_{i=1}^n(b_{\sigma(i)}-a_i)^{-1}.
	\end{align*}
	Since the signed product on the right-hand side
	is precisely the term indexed by $\sigma$ in the
	expansion of the Cauchy determinant
	$\det[(b_j-a_i)^{-1}]_{i,j=1}^n$,
	summing over all $\sigma\in\mathfrak S_n$ yields
	\begin{align}
		\sum_{\sigma\in\mathfrak S_n}
		R(\boldsymbol{a},\boldsymbol{b}_{\sigma})
		&=V(a_1,b_1,\ldots,a_n,b_n)
		\sum_{\sigma\in\mathfrak S_n}
		\operatorname{sgn}(\sigma)
		\prod_{i=1}^n(b_{\sigma(i)}-a_i)^{-1}\notag\\
		&=V(a_1,b_1,\ldots,a_n,b_n)
		\det[(b_j-a_i)^{-1}]_{i,j=1}^n.
		\label{eq:cauchy-product}
	\end{align}
	
	We now evaluate the two factors on the right-hand side
	of \eqref{eq:cauchy-product}.
	By Lemma~\ref{lem:cauchy} with $X=-\boldsymbol{a}$
	and $Y=\boldsymbol{b}$, we obtain
	\begin{align*}
		\det[(b_j-a_i)^{-1}]_{i,j=1}^n
		=V(-\boldsymbol{a})V(\boldsymbol{b})
		\prod_{i,j=1}^n(b_j-a_i)^{-1}
		=(-1)^{\binom n2}V(\boldsymbol{a})V(\boldsymbol{b})
		\prod_{i,j=1}^n(b_j-a_i)^{-1}.
	\end{align*}
	
	On the other hand, moving each $a_k$ to the left
	of $b_1,\ldots,b_{k-1}$ requires $k-1$ column
	interchanges. Hence the total number of interchanges
	is $\sum_{k=1}^n(k-1)=\binom n2$.
	By the Vandermonde determinant formula, we have
	\begin{align*}
		V(a_1,b_1,\ldots,a_n,b_n)=(-1)^{\binom n2}
		V(a_1,\ldots,a_n,b_1,\ldots,b_n)=(-1)^{\binom n2}
		V(\boldsymbol{a})V(\boldsymbol{b})
		\prod_{i,j=1}^n(b_j-a_i).
	\end{align*}
	Substituting both evaluations into
	\eqref{eq:cauchy-product}  and cancelling the signs and factors 
	$b_j-a_i$, we obtain 
	\begin{align}\label{eq:sym}
		\sum_{\sigma\in\mathfrak S_n}
		R(\boldsymbol{a},\boldsymbol{b}_{\sigma})
		=V(\boldsymbol{a})^2V(\boldsymbol{b})^2.
	\end{align}
	
	To derive \eqref{eq:join} from \eqref{eq:sym},
	we multiply both sides of \eqref{eq:sym} by
	$\prod_{k=1}^n F_z(a_k)F_w(b_k)$ and extract
	the coefficient of $a_1^Nb_1^N\cdots a_n^Nb_n^N$.
	By the linearity of coefficient extraction, we obtain
	\begin{align}
		&\sum_{\sigma\in\mathfrak S_n}
		[a_1^Nb_1^N\cdots a_n^Nb_n^N]
		\left(
		R(\boldsymbol{a},\boldsymbol{b}_{\sigma})
		\prod_{k=1}^n F_z(a_k)F_w(b_k)
		\right)\notag\\
		=&[a_1^Nb_1^N\cdots a_n^Nb_n^N]
		\left(
		V(\boldsymbol{a})^2V(\boldsymbol{b})^2
		\prod_{k=1}^n F_z(a_k)F_w(b_k)
		\right).
		\label{eq:join-coeff}
	\end{align}
	
	In \eqref{eq:join-coeff}, both the target monomial and
	$\prod_{k=1}^n F_w(b_k)$ are symmetric in the $b$-variables.
	Thus the $n!$ summands on the left are equal, and their sum is
	\begin{align}\label{eq:join-left}
		n!\,[a_1^Nb_1^N\cdots a_n^Nb_n^N]
		\left(
		R(\boldsymbol{a},\boldsymbol{b})
		\prod_{k=1}^n F_z(a_k)F_w(b_k)
		\right).
	\end{align}
	
	We next evaluate the right-hand side of
	\eqref{eq:join-coeff}.
	Since the $a$- and $b$-variables are independent,
	we may extract their coefficients separately.
	Applying Lemma~\ref{lem:square} twice, we obtain
	\begin{align}
		&[a_1^Nb_1^N\cdots a_n^Nb_n^N]
		\left(
		V(\boldsymbol{a})^2V(\boldsymbol{b})^2
		\prod_{k=1}^n F_z(a_k)F_w(b_k)
		\right)\notag\\
		=&[a_1^N\cdots a_n^N]
		\left(V(\boldsymbol{a})^2
		\prod_{k=1}^n F_z(a_k)\right)\cdot[b_1^N\cdots b_n^N]
		\left(V(\boldsymbol{b})^2
		\prod_{k=1}^n F_w(b_k)\right)\notag\\
		=&(n!)^2H_{n,r}(z)H_{n,r}(w).
		\label{eq:join-right}
	\end{align}
	Combining \eqref{eq:join-coeff}--\eqref{eq:join-right}
	and dividing both sides by $n!$ yields \eqref{eq:join}.
\end{proof}

\section{Expansion in pairs of columns}\label{sec:pair}

Our aim is to express $B_{n,r}(z)B_{n,r}(w)$
as a polynomial in $z+w$ and $zw$.
To this end, we extract the coefficient in
\eqref{eq:join} with respect to one pair of
variables $a_k,b_k$ at a time.

Fix $1\leq k\leq n$ and expand the Vandermonde
determinant in \eqref{eq:join} along the two columns
corresponding to $a_k$ and $b_k$.
Number the rows from $0$ to $2n-1$ and fix
$0\leq i<j<2n$. Dividing the corresponding minor
by $b_k-a_k$ gives
\begin{align*}
	\frac{a_k^ib_k^j-a_k^jb_k^i}{b_k-a_k}
	=(a_kb_k)^i\frac{b_k^{j-i}-a_k^{j-i}}{b_k-a_k}
	=\sum_{h=i}^{j-1}a_k^hb_k^{i+j-1-h}.
\end{align*}
For $i\leq h\leq j-1$, both $h$ and $i+j-1-h$
lie between $0$ and $N=2n-2$.
Hence, extracting the coefficients of $a_k^N$
and $b_k^N$ separately and applying \eqref{eq:rule},
we obtain
\begin{align}
	Q(z,w)
	&=[a_k^Nb_k^N]\left(
	F_z(a_k)F_w(b_k)
	\frac{a_k^ib_k^j-a_k^jb_k^i}{b_k-a_k}
	\right)\notag\\
	&=\sum_{h=i}^{j-1}
	\bigl([a_k^N](a_k^hF_z(a_k))\bigr)
	\bigl([b_k^N](b_k^{i+j-1-h}F_w(b_k))\bigr)
	\notag\\
	&=\sum_{h=i}^{j-1}f_h(z)f_{i+j-1-h}(w).
	\label{eq:Q}
\end{align}
Replacing $h$ by $i+j-1-h$ in \eqref{eq:Q}
yields $Q(z,w)=Q(w,z)$.

Let $s$ be an indeterminate independent of $z$ and $w$.
Define the linear map $\mathcal L_s$ by
\begin{align}\label{eq:srule}
	\mathcal L_s\left(\sum_{k=0}^d c_k s^k\right)
	=\sum_{k=0}^d\frac{c_k}{k+1},
\end{align}
where the coefficients $c_k$ are independent of $s$.
In particular, $\mathcal L_s(ks^{k-1})=1$ for every $k\geq1$.

We recall the following two-variable case of the
fundamental theorem of symmetric polynomials.

\begin{lemma}[{\cite[Theorem~8.5]{Sambale}}]
	\label{lem:symmetric}
	Let $G(x,y)\in\mathbb R[x,y]$ be a symmetric polynomial.
	Then there exists a unique polynomial
	$F(u,v)\in\mathbb R[u,v]$ such that
	$G(x,y)=F(x+y,xy)$.
\end{lemma}

Our goal is to express $Q(z,w)$ in terms of determinants
of order two. Write $\partial_u=\partial/\partial u$.
Since $f_{h+1}'(u)=f_h(u)$ for $h\geq0$, applying
$\partial_z-\partial_w$ to \eqref{eq:Q} yields a determinant
of order two after cancellation.
Since $\partial_z-\partial_w$ vanishes on every polynomial
in $z+w$, we also need $Q(0,z+w)$ to recover $Q(z,w)$.
In the following two lemmas, we first express each symmetric
polynomial in $x,y$ appearing inside $\mathcal L_s$ as a
polynomial in $x+y$ and $xy$, and then make the substitutions
\begin{align}\label{eq:substitution}
	x+y=z+w,\qquad xy=zws
\end{align}
before applying $\mathcal L_s$.

\begin{lemma}\label{lem:recover}
	Let $G(x,y)\in\mathbb R[x,y]$ be a symmetric polynomial.
	Then
	\begin{align}\label{eq:recover}
		G(z,w)=G(0,z+w)+zw\,\mathcal L_s\!\left(
		\frac{(\partial_x-\partial_y)G(x,y)}{y-x}
		\right).
	\end{align}
\end{lemma}

\begin{proof}
	By Lemma~\ref{lem:symmetric}, there exists a polynomial
	$F(u,v)\in\mathbb R[u,v]$ such that
	$G(x,y)=F(x+y,xy)$.
	Collecting terms in $F(u,v)$ by powers of $v$, we write
	\begin{align*}
		F(u,v)
		=\sum_{i=0}^m\sum_{k=0}^d a_{i,k}u^iv^k
		=\sum_{k=0}^d g_k(u)v^k,
	\end{align*}
	where $a_{i,k}\in\mathbb R$ and
	$g_k(u)=\sum_{i=0}^m a_{i,k}u^i$ for $0\leq k\leq d$.
	Substituting $u=x+y$ and $v=xy$ gives
	\begin{align*}
		G(x,y)=\sum_{k=0}^d g_k(x+y)(xy)^k.
	\end{align*}
	In particular, setting $x=0$ and $y=z+w$ yields
	$G(0,z+w)=g_0(z+w)$.
	
	Since $(\partial_x-\partial_y)(x+y)=0$ and
	$(\partial_x-\partial_y)(xy)=y-x$, we have
	\begin{align*}
		\frac{(\partial_x-\partial_y)G(x,y)}{y-x}
		=\sum_{k=1}^d k g_k(x+y)(xy)^{k-1}.
	\end{align*}
	Making the substitutions in \eqref{eq:substitution}
	and using $\mathcal L_s(ks^{k-1})=1$ from
	\eqref{eq:srule}, we obtain
	\begin{align*}
		zw\,\mathcal L_s\!\left(
		\frac{(\partial_x-\partial_y)G(x,y)}{y-x}
		\right)
		&=\sum_{k=1}^d g_k(z+w)(zw)^k
		\mathcal L_s(ks^{k-1})\\
		&=\sum_{k=1}^d g_k(z+w)(zw)^k\\
		&=G(z,w)-G(0,z+w).
	\end{align*}
	This proves \eqref{eq:recover}.
\end{proof}

We now apply Lemma~\ref{lem:recover} to the symmetric
polynomial $Q$ defined in \eqref{eq:Q}.

\begin{lemma}\label{lem:minor}
	For $0\leq i<j<2n$, we have
	\begin{align}\label{eq:minor}
		Q(z,w)
		=f_i(0)f_j'(z+w)-f_j(0)f_i'(z+w)
		+zw\,\mathcal L_s\!\left(
		\frac{f_i'(x)f_j'(y)-f_j'(x)f_i'(y)}{y-x}
		\right),
	\end{align}
	where $f_\ell'(u)$ denotes the derivative of $f_\ell(t)$
	evaluated at $t=u$.
\end{lemma}

\begin{proof}
By \eqref{eq:Q} and the relation $f_{h+1}'=f_h$, we have
\begin{align}
	\partial_x Q(x,y)
	&=f_i'(x)f_{j-1}(y)
	+\sum_{h=i+1}^{j-1}f_{h-1}(x)f_{i+j-1-h}(y)\notag\\
	&=f_i'(x)f_j'(y)
	+\sum_{h=i}^{j-2}f_h(x)f_{i+j-2-h}(y),
	\label{eq:Qx2}\\
	\partial_y Q(x,y)
	&=\sum_{h=i}^{j-2}f_h(x)f_{i+j-2-h}(y)
	+f_j'(x)f_i'(y).
	\label{eq:Qy}
\end{align}
Subtracting \eqref{eq:Qy} from \eqref{eq:Qx2} cancels
the identical sums and gives
\begin{align*}
	(\partial_x-\partial_y)Q(x,y)
	=f_i'(x)f_j'(y)-f_j'(x)f_i'(y).
\end{align*}
	
	Next, since $f_h(0)=0$ for every $h\geq1$,
	\eqref{eq:Q} gives
	\begin{align*}
		Q(0,z+w)
		=f_i(0)f_{j-1}(z+w)
		=f_i(0)f_j'(z+w)-f_j(0)f_i'(z+w).
	\end{align*}
	Substituting both identities into \eqref{eq:recover}
	proves \eqref{eq:minor}.
\end{proof}

We now apply Lemma~\ref{lem:minor} to a pair of columns
in \eqref{eq:join}. Write
\begin{align*}
	\mathbf v(u)&=(1,u,\ldots,u^{2n-1})^{\mathsf T},\\
	\mathbf f(u)&=(f_0(u),f_1(u),\ldots,f_{2n-1}(u))^{\mathsf T}.
\end{align*}

\begin{lemma}\label{lem:columns}
	Let $A$ be a $2n\times(2n-2)$ matrix whose entries are
	independent of $a,b,x,y,s$. Then
	\begin{align}\label{eq:columns}
		&[a^Nb^N]\left(
		F_z(a)F_w(b)
		\frac{\det[\mathbf v(a),\mathbf v(b),A]}{b-a}
		\right)\notag\\
		=&\det[\mathbf f(0),\mathbf f'(z+w),A]
		+zw\,\mathcal L_s\!\left(
		\frac{\det[\mathbf f'(x),\mathbf f'(y),A]}{y-x}
		\right),
	\end{align}
	where $x+y=z+w$ and $xy=zws$.
\end{lemma}

\begin{proof}
	Expand all three determinants in \eqref{eq:columns}
	along the first two columns. For fixed rows $i<j$,
	the signed complementary minor is the same in all three
	expansions and depends only on $A$. Hence it suffices
	to verify \eqref{eq:columns} for the corresponding
	minors of order two.
	
	By \eqref{eq:Q}, the minor on the left gives
	\begin{align*}
		[a^Nb^N]\left(
		F_z(a)F_w(b)\frac{a^ib^j-a^jb^i}{b-a}
		\right)=Q(z,w).
	\end{align*}
	The two minors on the right are
	\begin{align*}
		\begin{vmatrix}
			f_i(0)&f_i'(z+w)\\
			f_j(0)&f_j'(z+w)
		\end{vmatrix}
		\quad\text{and}\quad
		\begin{vmatrix}
			f_i'(x)&f_i'(y)\\
			f_j'(x)&f_j'(y)
		\end{vmatrix}.
	\end{align*}
	The desired identity now follows from
	Lemma~\ref{lem:minor}.
\end{proof}

Moving a pair of adjacent columns past one column
requires two transpositions and preserves the determinant.
Thus Lemma~\ref{lem:columns} applies to each pair
$a_k,b_k$ in \eqref{eq:join}.

For $m\geq0$, write
\begin{align*}
	X_m=(x_1,y_1,\ldots,x_m,y_m),
	\qquad \boldsymbol{s}=(s_1,\ldots,s_m),
\end{align*}
where
	$x_k+y_k=z+w, x_ky_k=zws_k,
	 1\leq k\leq m$.
Let $\mathcal L_{\boldsymbol{s}}
=\mathcal L_{s_1}\cdots\mathcal L_{s_m}$.
By \eqref{eq:srule}, we have
\begin{align*}
	\mathcal L_{\boldsymbol{s}}
	(s_1^{a_1}\cdots s_m^{a_m})
	=\prod_{k=1}^m\frac{1}{a_k+1}.
\end{align*}
For $m=0$, we take $\mathcal L_{\boldsymbol{s}}$
to be the identity map and $V(\varnothing)=1$.

\begin{lemma}\label{lem:pairsV}
	For $m\geq0$, we have
	\begin{align}
		\frac{V(X_m)}{\prod_{k=1}^m(y_k-x_k)}
		&=(zw)^{m(m-1)}V(\boldsymbol{s})^2,
		\label{eq:V1}\\
		\frac{V(z+w,X_m)}{\prod_{k=1}^m(y_k-x_k)}
		&=(zw)^{m^2}V(\boldsymbol{s})^2s_1\cdots s_m,
		\label{eq:V2}
	\end{align}
	where $V(z+w,X_m)=V(z+w,x_1,y_1,\ldots,x_m,y_m)$.
\end{lemma}

\begin{proof}
	After cancelling the factors $y_k-x_k$ in $V(X_m)$,
	only the differences between distinct pairs remain.
	For $1\leq i<j\leq m$ and $u\in\{x_i,y_i\}$,
	we have
	\begin{align*}
		(x_j-u)(y_j-u)
		=u^2-(z+w)u+zws_j
		=zw(s_j-s_i),
	\end{align*}
	since $u^2-(z+w)u+zws_i=0$.
	Taking $u=x_i$ and $u=y_i$ and multiplying
	the two identities gives
	\begin{align*}
		(x_j-x_i)(y_j-x_i)(x_j-y_i)(y_j-y_i)
		=(zw)^2(s_j-s_i)^2.
	\end{align*}
	Taking the product over all $1\leq i<j\leq m$
	yields
	\begin{align*}
		\frac{V(X_m)}{\prod_{k=1}^m(y_k-x_k)}
		=(zw)^{2\binom{m}{2}}
		\prod_{1\leq i<j\leq m}(s_j-s_i)^2
		=(zw)^{m(m-1)}V(\boldsymbol{s})^2,
	\end{align*}
	which proves \eqref{eq:V1}.
	
	Moreover, since $x_k+y_k=z+w$ and $x_ky_k=zws_k$,
	we have
	$(x_k-z-w)(y_k-z-w)=x_ky_k=zws_k$.
	Hence
	\begin{align*}
		V(z+w,X_m)
		=V(X_m)\prod_{k=1}^m(x_k-z-w)(y_k-z-w)
		=(zw)^mV(X_m)s_1\cdots s_m.
	\end{align*}
	Combining the last equality with \eqref{eq:V1}
	and using $m(m-1)+m=m^2$ gives \eqref{eq:V2}.
\end{proof}
	
	To extract the Vandermonde factors in \eqref{eq:columns},
	let $g=(g_k)_{k\geq0}$ be a sequence of polynomials.
	For $\boldsymbol{x}=(x_1,\ldots,x_q)$, define
	\begin{align}\label{eq:D}
		D_g(\boldsymbol{x})
		=\frac{\det[g_{i-1}(x_j)]_{i,j=1}^q}
		{V(\boldsymbol{x})}.
	\end{align}
	Since the numerator is an alternating polynomial,
	$D_g(\boldsymbol{x})$ is a symmetric polynomial by
	\cite[Proposition~3.3]{Bergeron}. 
We now apply \eqref{eq:D} to the polynomial sequences
$f=(f_0,f_1,\ldots)$ and $f'=(f_0',f_1',\ldots)$
to obtain a two-term expansion for
$B_{n,r}(z)B_{n,r}(w)$.

\begin{proposition}\label{prop:two}
	For $n\geq1$ and $r\geq0$, we have
	\begin{align}\label{eq:two}
		n!\,B_{n,r}(z)B_{n,r}(w)
		=(zw)^n\mathcal L_{\boldsymbol{s}}\!\left(
		V(\boldsymbol{s})^2D_{f'}(X_n)
		\right)+n\mathcal L_{\boldsymbol{s}}\!\left(
		V(\boldsymbol{s})^2s_1\cdots s_{n-1}
		D_f(z+w,X_{n-1})
		\right),
	\end{align}
	where $\boldsymbol{s}=(s_1,\ldots,s_n)$ in the first
	term and $\boldsymbol{s}=(s_1,\ldots,s_{n-1})$
	in the second term.
\end{proposition}

\begin{proof}
	We apply Lemma~\ref{lem:columns} successively to the
	$n$ pairs of columns in \eqref{eq:join}, using a
	separate variable $s_k$ for each pair.
	
	For $j\neq k$, the factors $F_z(a_j)F_w(b_j)$
	and $b_j-a_j$ are independent of $a_k$ and $b_k$.
	Moreover, since $\mathcal L_{s_k}$ acts only on $s_k$,
	it commutes with coefficient extraction in $a_j$ and $b_j$.
	Thus, whenever we choose the second term of
	\eqref{eq:columns}, we retain the denominator $y_k-x_k$.
	After extracting all the coefficients, we cancel
	the denominators, make the substitutions
	$x_k+y_k=z+w$ and $x_ky_k=zws_k$, and then apply
	the corresponding linear functionals.
	
	Choosing the first term of \eqref{eq:columns} more
	than once produces two identical columns $\mathbf f(0)$,
	so the determinant vanishes.
	Hence only two cases need to be considered.
	
	\smallskip
	\noindent\emph{Case 1. The second term is chosen $n$ times.}
	
	Each pair contributes a factor $zw$ and two columns
	$\mathbf f'(x_k),\mathbf f'(y_k)$.
	By \eqref{eq:D}, the resulting determinant is
	$V(X_n)D_{f'}(X_n)$.
	Dividing by the corresponding denominators and
	applying \eqref{eq:V1} with $m=n$, we obtain
	\begin{align*}
		\frac{V(X_n)D_{f'}(X_n)}
		{\prod_{k=1}^n(y_k-x_k)}
		=(zw)^{n(n-1)}V(\boldsymbol{s})^2D_{f'}(X_n).
	\end{align*}
	Multiplying by $(zw)^n$ and applying
	$\mathcal L_{\boldsymbol{s}}$ gives the contribution
	\begin{align}\label{eq:case1}
		(zw)^n(zw)^{n(n-1)}
		\mathcal L_{\boldsymbol{s}}\!\left(
		V(\boldsymbol{s})^2D_{f'}(X_n)
		\right).
	\end{align}
	
	\smallskip
	\noindent\emph{Case 2. The first term is chosen exactly once.}
	
	There are $n$ choices for the pair contributing
	the columns $\mathbf f(0)$ and $\mathbf f'(z+w)$.
	If the $k$th pair is chosen, moving these two columns
	to the front requires $4(k-1)$ column interchanges,
	so the sign of the determinant remains unchanged.
	Relabel the remaining pairs as $(x_i,y_i)$ for
	$1\leq i\leq n-1$.
	Since the same rule \eqref{eq:srule} applies to
	each $s_i$, all $n$ choices give the same contribution.
	Hence it suffices to compute the contribution of
	one choice and multiply it by $n$.
	
	Since $\mathbf f(0)=(1,0,\ldots,0)^{\mathsf T}$,
	expanding along the first column removes the first
	row and the first column.
	By $f_{h+1}'(u)=f_h(u)$, each remaining column becomes
	\begin{align*}
		(f_0(u),f_1(u),\ldots,f_{2n-2}(u))^{\mathsf T}.
	\end{align*}
	Thus, by \eqref{eq:D}, the remaining determinant is
	$V(z+w,X_{n-1})D_f(z+w,X_{n-1})$.
	Applying \eqref{eq:V2} with $m=n-1$, we obtain
	\begin{align*}
		\frac{V(z+w,X_{n-1})}
		{\prod_{k=1}^{n-1}(y_k-x_k)}
		=(zw)^{(n-1)^2}V(\boldsymbol{s})^2
		s_1\cdots s_{n-1}.
	\end{align*}
	Since the remaining $n-1$ pairs contribute a factor
	$(zw)^{n-1}$, applying $\mathcal L_{\boldsymbol{s}}$
	and summing over the $n$ choices gives the total
	contribution
	\begin{align}\label{eq:case2}
		n(zw)^{n-1}(zw)^{(n-1)^2}
		\mathcal L_{\boldsymbol{s}}\!\left(
		V(\boldsymbol{s})^2s_1\cdots s_{n-1}
		D_f(z+w,X_{n-1})
		\right).
	\end{align}
	When $n=1$, there are no remaining pairs, and
	\eqref{eq:case2} reduces to
	$D_f(z+w)=f_0(z+w)$.
	
	By \eqref{eq:join} and \eqref{eq:Bdef}, the sum of
	\eqref{eq:case1} and \eqref{eq:case2} is
	\begin{align*}
		n!\,H_{n,r}(z)H_{n,r}(w)
		=n!\,(zw)^{n(n-1)}B_{n,r}(z)B_{n,r}(w).
	\end{align*}
	Since $(n-1)+(n-1)^2=n(n-1)$, cancelling the common
	factor $(zw)^{n(n-1)}$ in $\mathbb R[z,w]$
	gives \eqref{eq:two}. This completes the proof.
\end{proof}

\section{Positivity of the symmetric expansion}\label{sec:positive}

Since Lemma~\ref{lem:factor} already settles the case
$r=0$ of Theorem~\ref{thm:main}, we assume $r\geq1$
in the following analysis of \eqref{eq:two}.
We now evaluate the two quotients $D_{f'}$ and $D_f$
in \eqref{eq:two}. The denominators in \eqref{eq:diff}
suggest introducing a second linear functional,
defined on monomials by
\begin{align}\label{eq:trule}
	\mathcal M_t(t^k)=k!,\qquad k\geq0.
\end{align}
For $\boldsymbol{t}=(t_1,\ldots,t_d)$, we apply this rule
separately to each variable, so that
$\mathcal M_{\boldsymbol{t}}(t_1^{a_1}\cdots t_d^{a_d})
=a_1!\cdots a_d!$. When the list of variables is empty,
$\mathcal M_{\boldsymbol{t}}$ is understood to be the identity. The two
functionals act on disjoint sets of variables and hence commute.

Applying $\mathcal M_t$ to $t^h f_i(-t)$ replaces
$t^{i+\ell+h}$ by $(i+\ell+h)!$.
The resulting factorial ratio
$(i+\ell+h)!/(i+\ell)!$ is a polynomial of degree
$h$ in $\ell$, whose $r$th forward difference
vanishes whenever $h<r$.

\begin{lemma}\label{lem:orth}
  For every $i\ge0$, we have
  \begin{enumerate}[label=(\roman*)]
    \item $\mathcal M_t\bigl(t^h f_i(-t)\bigr)=0$ for $0\le h<r$.
    \item $\mathcal M_t\bigl(t^{h+1} f_i'(-t)\bigr)=0$ for $0\le h<r-1$.
  \end{enumerate}
\end{lemma}

\begin{proof}
  (i)
  Substituting \eqref{eq:diff} and applying \eqref{eq:trule} gives
\begin{align*}
  \mathcal M_t\bigl(t^h f_i(-t)\bigr)
  =(-1)^i\sum_{\ell=0}^r(-1)^\ell\binom r\ell
  \frac{(i+\ell+h)!}{(i+\ell)!}
  =(-1)^i\sum_{\ell=0}^r(-1)^\ell\binom r\ell
  \prod_{k=1}^h(i+\ell+k).
\end{align*}
For fixed $i$ and $h$, let
$q(u)=\prod_{k=1}^h(i+u+k)$.
Since $q(u)$ is a polynomial of degree $h<r$,
it follows from \cite[Lemma~2.3]{GK16} that
$\sum_{\ell=0}^r(-1)^\ell\binom r\ell q(\ell)
	=(-1)^r\Delta^r q(0)=0$.
Hence (i) follows.

  (ii) Note that $\mathcal M_t(kt^{k-1})=\mathcal M_t(t^k)$ for $k\ge 1$.
  It follows that $\mathcal M_t(g'(t))=\mathcal M_t(g(t))$ whenever $g(0)=0$.
  Let $g(t)=t^{h+1}f_i(-t)$. Then $g(0)=0$ and
 $g'(t)=(h+1)t^h f_i(-t)-t^{h+1}f_i'(-t)$.
  Substituting into $\mathcal M_t(g'(t))=\mathcal M_t(g(t))$
  gives
\begin{align*}
  \mathcal M_t\bigl(t^{h+1}f_i'(-t)\bigr)
  =(h+1)\mathcal M_t\bigl(t^h f_i(-t)\bigr)
  -\mathcal M_t\bigl(t^{h+1}f_i(-t)\bigr).
\end{align*}
  Both terms on the right-hand side vanish by (i) when $h<r-1$.
  This completes the proof.
\end{proof}

Since $V(\boldsymbol{s})^2$ may have negative coefficients,
we use two standard results on real symmetric matrices
to determine the signs of the terms in \eqref{eq:two}.
The same argument applies to both $\mathcal L_{\boldsymbol{s}}$
and $\mathcal M_{\boldsymbol{t}}$.

\begin{lemma}[{\cite[Theorem~7.2.5(b)]{HJ}}]\label{lem:sylvester}
  Let $A\in\mathbb{C}^{n\times n}$ be Hermitian.
  If every leading principal minor of $A$ is positive,
  then $A$ is positive definite.
\end{lemma}

\begin{lemma}[{\cite[Theorem~10.1]{Higham}}]\label{lem:chol}
  If $A \in \mathbb{R}^{n \times n}$ is symmetric positive definite,
  then there is a unique upper triangular matrix $R\in\mathbb{R}^{n\times n}$
  with positive diagonal entries such that $A=R^{\mathsf T}R$.
\end{lemma}

The following lemma is a consequence of classical results
on totally positive matrices (see, e.g., \cite{FJS17,GPR20}).
For completeness, we give a direct proof using the
Vandermonde and Cauchy determinant formulas.

\begin{lemma}\label{lem:matrix}
  Let $\mu_k=1/(k+1)$ for all $k\ge0$, or let $\mu_k=k!$ for all
  $k\ge0$. For integers $h\ge0$ and $q\ge1$ the Hankel matrix
  $G=[\mu_{h+i+j}]_{i,j=0}^{q-1}$ is positive definite.
\end{lemma}

\begin{proof}
  If $\mu_k=1/(k+1)$, apply Lemma~\ref{lem:cauchy} with the lists
  $0,\ldots,q-1$ and $h+1,\ldots,h+q$. This gives
\begin{align*}
  \det G=\frac{V(0,1,\ldots,q-1)^2}
  {\prod_{i,j=0}^{q-1}(h+1+i+j)}>0.
\end{align*}
  If $\mu_k=k!$, factor $(h+i)!$ out of row $i$. The entry in column
  $j$ becomes $\prod_{k=1}^j(h+i+k)$, a monic polynomial in $i$ of
  degree $j$. Lemma~\ref{lem:vander} gives
$\det G=V(0,1,\ldots,q-1)\prod_{i=0}^{q-1}(h+i)!>0$.
  The same computations apply to every leading principal submatrix.
  The conclusion follows from Lemma~\ref{lem:sylvester}. This completes the proof.
\end{proof}

\begin{lemma}\label{lem:positive}
  Let $p$ be a nonzero polynomial with real coefficients
  in the variables $\boldsymbol{s}$ and $\boldsymbol{t}$,
  where either list may be empty.
  Then for any monomial $m$ in these variables
  with coefficient one, we have
$\mathcal{L}_{\boldsymbol{s}}
  \mathcal{M}_{\boldsymbol{t}}(mp^2)>0$.
\end{lemma}

\begin{proof}
  We proceed by induction on the total number of variables.
  If there are no variables, then $p$ is a nonzero real
  constant and the assertion is immediate.

  Choose a variable $u$ and write
\begin{align*}
  m=u^hm_0
  \quad\text{and}\quad
  p=\sum_{j=0}^{q-1}a_ju^j,
\end{align*}
  where $m_0$ and the coefficients $a_j$ are independent of $u$.
  Applying the corresponding linear functional to the variable
  $u$ sends $mp^2$ to
\begin{align*}
  m_0\sum_{i,j=0}^{q-1}\mu_{h+i+j}a_ia_j
  =m_0\boldsymbol{a}^{\mathsf T}G\boldsymbol{a},
\end{align*}
  where $\mu_k$ is as in Lemma~\ref{lem:matrix},
$G=[\mu_{h+i+j}]_{i,j=0}^{q-1}
  \text{ and }
  \boldsymbol{a}=(a_0,\ldots,a_{q-1})^{\mathsf T}$.

  By Lemma~\ref{lem:matrix}, $G$ is positive definite.
  It follows from Lemma~\ref{lem:chol} that
  $G=R^{\mathsf T}R$ for some invertible upper triangular
  matrix $R$.
  Writing $(b_0,\ldots,b_{q-1})^{\mathsf T}=R\boldsymbol{a}$,
  we obtain
\begin{align*}
  m_0\boldsymbol{a}^{\mathsf T}G\boldsymbol{a}
  =m_0(R\boldsymbol{a})^{\mathsf T}(R\boldsymbol{a})
  =m_0\sum_{j=0}^{q-1}b_j^2.
\end{align*}
  Since $R$ is invertible and $p\neq 0$, at least one
  of the polynomials $b_j$ is nonzero.
  Applying the remaining linear functionals and using
  the induction hypothesis, we obtain the desired inequality.
  This completes the proof.
\end{proof}

We can now evaluate $D_g$ in \eqref{eq:D}. The idea is to insert
monomials of the missing degrees above the rows of the determinant.
Lemma~\ref{lem:vander} then evaluates the larger determinant,
while the orthogonality conditions in the following lemma
allow us to recover the original determinant.

\begin{lemma}\label{lem:eval}
	Let $d\geq0$, $q\geq1$ and $\omega(t)\in\{1,t\}$.
	Suppose that, for $0\leq i<q$, the polynomial $g_i(x)$
	has leading term $x^{d+i}/(d+i)!$ and satisfies
	$\mathcal M_t(t^k\omega(t)g_i(-t))=0$ for $0\leq k<d$.
	Then, for $X=(X_1,\ldots,X_q)$ and
	$\boldsymbol{t}=(t_1,\ldots,t_d)$, we have
	\begin{align}\label{eq:eval}
		D_g(X)=C\,\mathcal M_{\boldsymbol{t}}\!\left(
		V(\boldsymbol{t})^2\prod_{\ell=1}^d
		\left(\omega(t_\ell)\prod_{j=1}^q(t_\ell+X_j)\right)
		\right),
	\end{align}
	where $C>0$ is independent of $X$.
\end{lemma}

\begin{proof}
  Take the polynomials $1,x,\ldots,x^{d-1},g_0(x),\ldots,g_{q-1}(x)$
  as rows and evaluate them at the column arguments
  $-t_1,\ldots,-t_d,X_1,\ldots,X_q$. Since their degrees are
  consecutive, starting at zero, Lemma~\ref{lem:vander} gives
\begin{align*}
  \frac{V(-\boldsymbol{t})V(X)}{\prod_{i=0}^{q-1}(d+i)!}
  \prod_{\ell=1}^d\prod_{j=1}^q(t_\ell+X_j).
\end{align*}
  The factors $t_\ell+X_j$ are the differences between the arguments
  in the two lists. When $d=0$, there are no auxiliary variables,
  and the formula holds with $C=1/\prod_{i=0}^{q-1}i!$.

  Suppose now that $d>0$. Multiply the determinant by
  $V(-\boldsymbol{t})\prod_\ell\omega(t_\ell)$ and apply $\mathcal M_{\boldsymbol{t}}$.
  Since $V(-\boldsymbol{t})^2=V(\boldsymbol{t})^2$, we obtain
\begin{align*}
  \frac{V(X)}{\prod_{i=0}^{q-1}(d+i)!}\,
  \mathcal M_{\boldsymbol{t}}\!\left(V(\boldsymbol{t})^2\prod_{\ell=1}^{d}
  \left(\omega(t_\ell)\prod_{j=1}^{q}(t_\ell+X_j)\right)\right).
\end{align*}

  Alternatively, expand the same determinant along its first $d$
  columns. If the selected rows include some $g_i$, then each term
  of the corresponding minor contains a factor $g_i(-t_\ell)$
  for some $\ell$. Within the minor, no other factor in this term
  depends on $t_\ell$. Since the additional factor $V(-\boldsymbol{t})$
  has degree at most $d-1$ in $t_\ell$, the functional in that
  variable is applied to a linear combination of
  $t_\ell^k\omega(t_\ell)g_i(-t_\ell)$ with $k<d$.
  All these terms vanish by hypothesis.

  The only surviving minor is the one corresponding to the first
  $d$ rows. Its sign is positive, and its determinant is $V(-\boldsymbol{t})$,
  while the complementary determinant is $V(X)D_g(X)$ by
  \eqref{eq:D}. Thus, we obtain the second evaluation
\begin{align*}
  V(X)D_g(X)\,\mathcal M_{\boldsymbol{t}}\!\left(V(\boldsymbol{t})^2\prod_{\ell=1}^d\omega(t_\ell)\right).
\end{align*}
  Equating the two expressions and cancelling $V(X)$ gives
  \eqref{eq:eval}, with
\begin{align*}
  C^{-1}=\left(\prod_{i=0}^{q-1}(d+i)!\right)
  \mathcal M_{\boldsymbol{t}}\!\left(V(\boldsymbol{t})^2\prod_{\ell=1}^d\omega(t_\ell)\right).
\end{align*}
  By Lemma~\ref{lem:positive}, applied with $p=V(\boldsymbol{t})$ and
  $m=\prod_\ell\omega(t_\ell)$, the functional value above is
  positive. Hence $C>0$. This completes the proof.
\end{proof}

We now apply Lemma~\ref{lem:eval} to the two quotients
in \eqref{eq:two}.
For $D_{f'}(X_n)$, we take
\begin{align*}
  g_i(x)=f_i'(x),\qquad q=2n,\qquad d=r-1,\qquad \omega(t)=t,
\end{align*}
whereas for $D_f(z+w,X_{n-1})$, we take
\begin{align*}
  g_i(x)=f_i(x),\qquad q=2n-1,\qquad d=r,\qquad \omega(t)=1.
\end{align*}
Indeed, by \eqref{eq:diff}, the leading terms of $f_i'(x)$
and $f_i(x)$ are
$\frac{x^{r+i-1}}{(r+i-1)!}
  \text{ and } 
  \frac{x^{r+i}}{(r+i)!}$,
respectively.
The required orthogonality conditions follow from
Lemma~\ref{lem:orth}.
Note that when $r=1$, we have $d=0$ in the first case,
so no $t$-variables are involved.

We now determine which terms $(z+w)^a(zw)^b$
occur in \eqref{eq:two}. 
Since $x_k+y_k=z+w$ and $x_ky_k=zws_k$, we have
\begin{align}\label{eq:pairfactor}
	(t_j+x_k)(t_j+y_k)=t_j^2+(z+w)t_j+zws_k.
\end{align}
When expanding the product in \eqref{eq:eval},
we choose one of the three terms on the right-hand
side of \eqref{eq:pairfactor} for each pair $x_k,y_k$
and each variable $t_j$. By Lemma~\ref{lem:symmetric}, every symmetric polynomial
in $z$ and $w$ has a unique expansion in powers of
$z+w$ and $zw$. In the following lemma, coefficients
are taken with respect to this expansion.

\begin{lemma}\label{lem:ranges}
	The coefficient of $(z+w)^a(zw)^b$ in the first term
	on the right-hand side of \eqref{eq:two} is positive
	for $n\leq b\leq nr$ and $0\leq a\leq nr-b$,
	and zero otherwise.
	Similarly, the coefficient of $(z+w)^a(zw)^b$ in the
	second term is positive for $0\leq b\leq(n-1)r$
	and $0\leq a\leq nr-b$, and zero otherwise.
\end{lemma}

\begin{proof}
	By \eqref{eq:eval}, each term of \eqref{eq:two} is a positive
	constant times the result of applying
	$\mathcal L_{\boldsymbol{s}}\mathcal M_{\boldsymbol{t}}$
	to the product of $V(\boldsymbol{s})^2V(\boldsymbol{t})^2$
	and a polynomial in $z+w,zw,\boldsymbol{s},\boldsymbol{t}$.
	We keep both squared factors intact and expand only the latter
	polynomial. In each of the two products below, every choice of
	terms gives a term of the form $(z+w)^a(zw)^bm$, where $m$ is
	a monomial in $\boldsymbol{s},\boldsymbol{t}$.
	By Lemma~\ref{lem:positive}, with
	$p=V(\boldsymbol{s})V(\boldsymbol{t})$, each such term
	contributes positively to the coefficient. We therefore
	need only enumerate the available choices.
	
	For $D_{f'}(X_n)$, each $t_j$ has weight $t_j$.
	By \eqref{eq:pairfactor}, the polynomial to be expanded,
	including the initial factor $(zw)^n$ in \eqref{eq:two}, is
	\begin{align*}
		(zw)^n\left(\prod_{j=1}^{r-1}t_j\right)
		\prod_{i=1}^{n}\prod_{j=1}^{r-1}
		(t_j^2+(z+w)t_j+zws_i).
	\end{align*}
	To obtain $(zw)^b$, we choose $zws_i$ from $b-n$ of the
	$n(r-1)$ factors. This is possible precisely when
	$n\leq b\leq nr$.
	The remaining $nr-b$ factors each offer a choice between
	$(z+w)t_j$ and $t_j^2$, giving every exponent $a$
	from $0$ to $nr-b$.
	
	For $D_f(z+w,X_{n-1})$, each $t_j$ has weight one.
	The initial argument $z+w$ contributes a factor $t_j+z+w$
	for each $t_j$. The polynomial to be expanded is now
	\begin{align*}
		\left(\prod_{i=1}^{n-1}s_i\right)
		\left(\prod_{j=1}^{r}(t_j+z+w)\right)
		\prod_{i=1}^{n-1}\prod_{j=1}^{r}
		(t_j^2+(z+w)t_j+zws_i).
	\end{align*}
	Only the $(n-1)r$ quadratic factors can supply $zw$.
	After choosing $b$ of these factors to contribute $zw$,
	the remaining $(n-1)r-b$ quadratic factors and the $r$
	linear factors can each contribute either one power of
	$z+w$ or none. Thus every exponent $a$ with
	$0\leq a\leq nr-b$ occurs, giving the second range.
\end{proof}

\begin{proof}[\textbf{Proof of Theorem~\ref{thm:main}}]
  Lemma~\ref{lem:factor} gives the degree of $B_{n,r}$ and the sign of
  its constant term. When $r=0$, the product is a positive constant.

  Let $r\ge1$. Since $(n-1)r\ge n-1$, the two ranges for $b$ in
  Lemma~\ref{lem:ranges} together cover all integers from $0$ to $nr$.
  When $r=1$, the two ranges are adjacent, whereas when $n=1$, the
  second range consists only of $b=0$. For each admissible $b$, the
  corresponding term contributes every exponent $a$ with
  $0\le a\le nr-b$. All contributions in the overlap of the two
  ranges are positive. Hence, dividing \eqref{eq:two} by $n!$
  gives precisely \eqref{eq:product}.
\end{proof}

\begin{proof}[\textbf{Proof of Corollary~\ref{cor:fisk}}]
	We first set $w=\overline z$ in \eqref{eq:product}.
	Since $B_{n,r}(z)$ has real coefficients, we have
	$B_{n,r}(\overline z)=\overline{B_{n,r}(z)}$.
	For $\re z\geq0$, we have $z+w=2\re z\geq0$
	and $zw=|z|^2\geq0$. Hence
	\begin{align*}
		|B_{n,r}(z)|^2
		=\sum_{a+b\leq nr}c_{a,b}(2\re z)^a|z|^{2b}
		\geq c_{0,0}=B_{n,r}(0)^2>0.
	\end{align*}
	Thus $B_{n,r}(z)$ is strictly Hurwitz stable.
	By \eqref{eq:Bdef}, $H_{n,r}(z)$ is weakly Hurwitz
	stable, with a zero of multiplicity exactly $n(n-1)$
	at the origin for $n\geq2$.
	
	Next, setting $w=0$ in \eqref{eq:product} gives
	\begin{align*}
		B_{n,r}(0)B_{n,r}(z)=\sum_{a=0}^{nr}c_{a,0}z^a.
	\end{align*}
	Since $c_{a,0}>0$ for $0\leq a\leq nr$, all coefficients
	of $B_{n,r}(z)$ have the same sign as $B_{n,r}(0)$,
	which is $(-1)^{\binom n2}$ by Lemma~\ref{lem:factor}.
	By \eqref{eq:Bdef}, all nonzero coefficients of
	$H_{n,r}(z)$ also have sign $(-1)^{\binom n2}$.
\end{proof}

\section*{Declaration of AI usage}
During the preparation of this manuscript, the authors used generative AI tools to assist in exploring possible approaches, checking technical details, and improving the exposition.
The authors verified the mathematical arguments, computations, proofs, and results and take full responsibility for the content of this manuscript.


\begin{thebibliography}{99}
	
	\bibitem{Bergeron}
	F. Bergeron,
	\textit{Algebraic Combinatorics and Coinvariant Spaces},
	CMS Treatises in Mathematics,
	A K Peters, Wellesley, MA, 2009.
	
  \bibitem{CGV}
  M.~Chasse, L.~Grabarek and M.~Visontai,
  \doi{10.1016/j.jat.2014.12.002}{Stable regions of Tur\'an expressions},
  J. Approx. Theory \textbf{192} (2015), 144--155.



  \bibitem{DZ}
  M.-J.~Ding and B.-X.~Zhu,
  \doi{10.1016/j.aam.2023.102591}{Some results related to Hurwitz stability
    of combinatorial polynomials},
  Adv. in Appl. Math. \textbf{152} (2024), Art.~102591.

  \bibitem{FJS17}
  S. Fallat, C.~R. Johnson and A.~D. Sokal,
  Total positivity of sums, Hadamard products and
  Hadamard powers: Results and counterexamples,
  Linear Algebra Appl. \textbf{520} (2017), 242--259.

  \bibitem{Fisk}
  S.~Fisk, \emph{Polynomials, roots, and interlacing},
  \href{https://arxiv.org/abs/math/0612833v2}{arXiv:math/0612833v2} (2008).

  \bibitem{GPR20}
  P. Grover, V.~S. Panwar and A.~S. Reddy,
  Positivity properties of some special matrices,
  Linear Algebra Appl. \textbf{596} (2020), 203--215.

  \bibitem{Guo}
  W.-M.~Guo,
  \doi{10.1515/math-2024-0085}{Zeros distribution and interlacing property
    for certain polynomial sequences}, Open Math. \textbf{22} (2024),
  Art.~20240085.

  \bibitem{GK16}
  J.~L. Gonz\'alez and K. Karu,
  Some non-finitely generated Cox rings,
  Compos. Math.
  \textbf{152} (2016), 984--996.

  \bibitem{Higham}
  N.~J.~Higham, \emph{Accuracy and Stability of Numerical Algorithms},
  2nd ed., SIAM, Philadelphia, PA, 2002,
  \doi{10.1137/1.9780898718027.ch10}{Chapter~10}.

  \bibitem{HJ}
  R.~A.~Horn and C.~R.~Johnson, \emph{Matrix Analysis}, 2nd ed.,
  Cambridge University Press, Cambridge, 2013.

  \bibitem{Kdet}
  C.~Krattenthaler,
  \href{https://arxiv.org/abs/math/9902004}{Advanced determinant calculus},
  S\'em. Lothar. Combin. \textbf{42} (1999), Art.~B42q, 67~pp.

  \bibitem{LY}
  L.~L.~Liu and X.~Yan,
  \doi{10.1016/j.aam.2022.102426}{Zeros distribution of the reverse strong
    Tur\'an expressions of polynomials sequences},
  Adv. in Appl. Math. \textbf{142} (2023), Art.~102426.
  
  \bibitem{LT}
  J.-G.~Luque and J.-Y.~Thibon,
  Hankel hyperdeterminants and Selberg integrals,
  J. Phys. A: Math. Gen.
  \textbf{36} (2003), 5267--5292.
  
  \bibitem{Sambale}
  B.~Sambale, An invitation to formal power series,
  Jahresber. Dtsch. Math.-Ver. \textbf{125} (2023), 3--69.

  \bibitem{Shi}
  W.~Shi, Weak Hurwitz stability of extended Tur\'an expressions for
  Stirling--Whitney--Riordan and Laguerre polynomials,
  preprint, \href{https://arxiv.org/abs/2610.35783}{arXiv:2610.35783v2} (2026).

  \bibitem{SpiveySteil}
  M.~Z.~Spivey and L.~L.~Steil,
  The $k$-binomial transforms and the Hankel transform,
  J. Integer Seq. \textbf{9} (2006), Article~06.1.1.

  \bibitem{ZSW}
  B.-X.~Zhu, \doi{10.1007/s10801-021-01035-9}{On a
    Stirling--Whitney--Riordan triangle}, J. Algebraic Combin.
  \textbf{54} (2021), 999--1019.
\end{thebibliography}
\end{document}